\documentclass[pdflatex,sn-mathphys-num]{sn-jnl}
\usepackage{amsmath,amssymb,mathtools}
\theoremstyle{thmstyleone}
\newtheorem{theorem}{Theorem}[section]
\newtheorem{lemma}[theorem]{Lemma}
\newtheorem{proposition}[theorem]{Proposition}
\theoremstyle{thmstylethree}
\newtheorem{example}[theorem]{Example}
\numberwithin{equation}{section}
\newcommand{\dd}{\,\mathrm{d}}
\newcommand{\R}{\mathbb R}
\newcommand{\E}{\mathbb E}
\newcommand{\hstar}{h_*}
\newcommand{\sig}{\sigma}
\hypersetup{pdftitle={Signs and zeros of higher derivatives of the period function for two-term Hamiltonians},pdfauthor={Kuilin Wu and Yongjin Li}}
\begin{document}
\title[Higher derivatives of the period function]{Signs and zeros of higher derivatives of the period function for two-term Hamiltonians}
\author*[1]{\fnm{Kuilin} \sur{Wu}}\email{wukuilin@126.com}
\author[2]{\fnm{Yongjin} \sur{Li}}\email{stslyj@mail.sysu.edu.cn}
\affil*[1]{\orgdiv{School of Mathematics and Statistics}, \orgname{Guizhou University}, \orgaddress{\city{Guiyang}, \postcode{550025}, \country{China}}}
\affil[2]{\orgdiv{School of Mathematics}, \orgname{Sun Yat-sen University}, \orgaddress{\city{Guangzhou}, \postcode{510275}, \country{China}}}
\abstract{We study the period as a function of energy near a planar center whose Hamiltonian is the sum of two quasi-homogeneous polynomials with the same positive integral weights. Assume that the lower weighted degree exceeds the sum of the weights and that the higher degree is odd. On the full period annulus every even derivative of positive order is strictly positive, and each odd derivative has exactly one simple zero. As the odd order $n$ increases, these zeros converge to the midpoint of the energy interval. We express the logarithmic displacement and the coefficient of the $1/n$ term in terms of the maxima of the square of the higher term on the unit level of the lower term. Examples with the same weights and degrees exhibit convergence from opposite sides. A probability measure representation extends both results to even values of the higher degree under angular symmetry. Without symmetry we obtain a sharp convexity criterion for ordinary even degrees and characterize equality.}
\maketitle

\section{Introduction}
Let $T(h)$ be the least period of the orbit of energy $h$ in the period annulus of the origin for
\begin{equation}\label{sys}
 \dot x=-H_y,\qquad \dot y=H_x,\qquad H=P+Q.
\end{equation}
The two nonzero real polynomials $P,Q$ have respective weighted degrees $p,m$ for the same positive integers $u,v$. Thus
\[
 P(t^ux,t^vy)=t^pP(x,y),\qquad Q(t^ux,t^vy)=t^mQ(x,y),\qquad t>0 .
\]
We assume that the origin is a center and that
\begin{equation}\label{range}
 w=u+v,\qquad m>p>w .
\end{equation}
We choose the sign of $H$ so that the origin is a strict local minimum. All derivatives in the main theorems refer to this energy $h$. This choice matters since higher derivatives depend on the parameter used to label the orbits.

The number of zeros of $T'$ for two homogeneous terms was the subject of Problem~12 of Gasull~\cite{Gasull}. Gasull, Guillamon, Ma\~nosa and Ma\~nosas~\cite{GGMM} studied a positive definite quadratic lower term. For degenerate centers, \'Alvarez, Gasull and Prohens~\cite{AGP} established uniqueness under restrictions on the degrees and weights. Zhuang and Liu~\cite[Theorem 1.1]{ZL} proved the general upper bound of one simple critical period, thereby answering Problem~12. Their indices for the vector fields are $p-w+1$ and $m-w+1$. In particular, their result already includes ordinary degrees four and five.

For higher derivatives the choice of transversal is important. Sabatini~\cite{Sab} expressed successive derivatives of the period along a transverse normalizer $W$ as orbit integrals. In the convention $[V,W]=\mu V$ for the planar field $V$, the integrands satisfy
\[
 \mu_1=\mu,\qquad \mu_{k+1}=\partial_W\mu_k+\mu\mu_k.
\]
In particular, $\partial_W\mu\ge0$ implies convexity in the flow parameter of $W$, since $\mu_2=\partial_W\mu+\mu^2$. His applications include Hamiltonians with separated variables. In our energy coordinates the recurrence has a simple interpretation given after Lemma~\ref{ann}. The signs of the individual integrands can vary with direction. We determine the signs of all even derivatives of the integral, the exact number of zeros at each odd order, and their asymptotic positions in the original energy.

\begin{theorem}\label{main}
Under \eqref{range}, let $m$ be odd. The energy interval is $(0,\hstar)$ with $\hstar<\infty$. For every integer $j\ge1$,
\[
 T^{(2j)}(h)>0\qquad (0<h<\hstar).
\]
For each positive odd integer $n$ there is a unique $h_n\in(0,\hstar)$ with $T^{(n)}(h_n)=0$. This zero is simple, and $h_n$ is the unique minimum point of $T^{(n-1)}$.
\end{theorem}

For the location of the zeros, put
\begin{equation}\label{defs}
 q=m/p,\qquad \kappa=w/p,\qquad \gamma=1-\kappa,\qquad r=2(q-1).
\end{equation}
Write $a(\theta)=P(\cos\theta,\sin\theta)$ and $b(\theta)=Q(\cos\theta,\sin\theta)$. For odd $m$ we shall see that $a>0$. Let
\begin{equation}\label{profile}
 \sig=b/a^q,\qquad M=\max|\sig|,\qquad U=\sig^2/M^2.
\end{equation}
Let $2L$ denote the largest order of a zero of $1-U$ on the circle. This is finite. Equivalently, $2L$ is the largest order of contact with its maximum of $Q^2$ restricted to $P=1$.

\begin{theorem}\label{loc}
Under the assumptions of Theorem~\ref{main}, as $n$ tends to infinity through odd integers,
\begin{equation}\label{introasym}
 \frac{h_n}{\hstar}
 =\frac12+\left(\gamma-\frac12+\frac1{2L}\right)
                 \frac{\log n}{4n}+\frac{C_H}{4n}+o(n^{-1}).
\end{equation}
The constant $C_H$ is given in \eqref{constant}. In particular, the zeros eventually lie to the right of the midpoint for ordinary homogeneous degrees. Example~\ref{examples} exhibits two systems with the same unequal weights and the same degrees for which the zeros approach from opposite sides.
\end{theorem}

The parity hypothesis in Theorems~\ref{main} and~\ref{loc} can be replaced by condition \eqref{sym} below. More precisely, if $P$ is positive off the origin and the normalized higher term has a symmetric distribution, Lemma~\ref{ann}, Proposition~\ref{mix}, both main theorems and the recovery formulas of Sections~\ref{rep} and~\ref{seczeros} remain valid under \eqref{range}, even when $m$ is even. For instance, $P=(x^2+y^2)^2$ and $Q=xy(x^2+y^2)^2$ have degrees four and six. Reflection in the $y$-axis preserves $P$ and changes the sign of $Q$. Section~\ref{even} treats convexity without this symmetry.

The midpoint is equidistant from the two real endpoint singularities. The relation between distances to singularities and zeros of successive derivatives occurs in P\'olya's theory and its extensions, including the work of Shaw and Prather~\cite{SP}. Here we obtain one real zero at each odd order and evaluate its displacement even when the outer divergence is logarithmic. We use a positive integral representation. Its scalar generating function and binomial moment law come from M{\l}otkowski and Penson~\cite{MP}. The estimates on the derivatives of the resulting kernel are given in Section~\ref{kernel}.

\section{The energy interval and a moment representation}\label{rep}
Set $c(\theta)=u\cos^2\theta+v\sin^2\theta$. When $a>0$, define
\begin{equation}\label{nu}
 Z=\int_0^{2\pi}c a^{-\kappa}\dd\theta,\qquad
 \dd\nu(\theta)=Z^{-1}c(\theta)a(\theta)^{-\kappa}\dd\theta .
\end{equation}
We will prove both theorems under the more general assumption
\begin{equation}\label{sym}
 a>0,\qquad \sig\ \text{and }-\sig\ \text{have the same distribution under }\nu .
\end{equation}
For example, reflection about either coordinate axis suffices if it preserves $P$ and reverses $Q$. Condition \eqref{sym} is meaningful also for even $m$.

\begin{lemma}\label{parity}
If $m$ is odd, \eqref{sym} holds. Whenever $a>0$ and \eqref{range} holds, the exponents in \eqref{defs} satisfy
\begin{equation}\label{arith}
 1/4\le\gamma<1,\qquad r\ge1-2\gamma.
\end{equation}
\end{lemma}
\begin{proof}
A sufficiently small periodic orbit bounds a disc containing no other equilibrium than the origin. The Hamiltonian is constant on the boundary and nonconstant inside. Its interior extrema can occur only at the origin. Hence, after a possible change of sign, the origin is a strict local minimum. For each fixed direction and all sufficiently small $R>0$,
\[
 0<H(R^u\cos\theta,R^v\sin\theta)
   =R^p\bigl(a(\theta)+R^{m-p}b(\theta)\bigr).
\]
Letting $R\downarrow0$ after division by $R^p$ gives $a\ge0$. If $a(\theta_0)=0$, the same inequality becomes $R^m b(\theta_0)>0$, so $b(\theta_0)>0$.

The map $(x,y)\mapsto((-1)^u x,(-1)^v y)$ multiplies each monomial of weighted degree $j$ by $(-1)^j$. Since $a\ge0$ and $a$ is not identically zero, $p$ is even. If $m$ is odd and $a(\theta_0)=0$, the image direction $\theta_1$ satisfies $a(\theta_1)=0$. Thus $b(\theta_0)>0$ and $-b(\theta_0)=b(\theta_1)>0$, a contradiction. Hence $a>0$. The map preserves angular measure, $a$ and $c$, while reversing the sign of $\sig$. This proves \eqref{sym}.

Positivity on the axes implies $p=2iu=2jv$ for positive integers $i,j$. Then $\kappa=1/(2i)+1/(2j)<1$, so $\kappa\le3/4$. If $\kappa>1/2$, one of $i,j$ equals one. Say $i=1$, so $u=jv$. Since both degrees are multiples of $v$, $r\ge2v/p=1/j=1-2\gamma$. If $\kappa\le1/2$ the second inequality is automatic.
\end{proof}

In the coordinates $x=R^u\cos\theta$, $y=R^v\sin\theta$, the Jacobian is $cR^{w-1}$. We have $H=aR^p+bR^m$ and $\dot\theta=H_R/(cR^{w-1})$. Put
\[
 \tau=\frac{(q-1)^{q-1}}{q^q}.
\]
Under \eqref{sym}, the continuous function $\sig$ attains both $M$ and $-M$, because $\nu$ has full support. In particular $U$ is nonconstant and analytic, so its maxima are isolated and of finite even order. The map
$\theta\mapsto(a^{-u/p}\cos\theta,a^{-v/p}\sin\theta)$ parametrizes $P=1$ regularly by the nonvanishing polar Jacobian. Thus the orders in \eqref{profile} agree with those on $P=1$.

\begin{lemma}\label{ann}
Under \eqref{sym} the outer energy is $\hstar=(\tau/M)^{1/(q-1)}$. On $(0,\hstar)$ the period is analytic and is given by
\begin{equation}\label{T}
 T(h)=\int_0^{2\pi}\frac{cR^{w-1}}{H_R}\dd\theta ,
\end{equation}
where $R$ is the smallest positive root of $H=h$.
\end{lemma}
\begin{proof}
On putting $z=aR^p$ the energy equation reads $h=z+\sig z^q$. For $\sig\ge0$ the right side increases from zero to infinity. For $\sig<0$ it has a single maximum $(\tau/|\sig|)^{1/(q-1)}$. Below the minimum of these maxima the inner roots form simple nested regular ovals by the implicit function theorem. They shrink uniformly to the origin as $h\downarrow0$ since $\min a>0$.

At a minimizing direction the derivative of the radial maximum with respect to $\theta$ vanishes. As $H_R=0$ there, we also have $H_\theta=0$. A closed orbit surrounding the origin must meet this ray. At energy $\hstar$ it would contain the equilibrium, and at greater energies there is no point on this ray. This proves the assertion about the full annulus. On each inner graph $\dot\theta>0$, giving \eqref{T}. Analyticity follows from the analytic implicit function theorem and compactness of the angle circle, locally in $h$.
\end{proof}

To relate \eqref{T} to the recurrence in the introduction, let $f=cR^{w-1}/H_R$. In coordinates $(h,\theta)$ we have $V=f^{-1}\partial_\theta$ and $W=\partial_h$. Thus $[V,W]=(f_h/f)V$ and induction gives $\mu_k=(\partial_h^k f)/f$. Since $\dd t=f\dd\theta$, integrating $\mu_k$ in time amounts to differentiating \eqref{T} under the integral sign. We shall instead first average over the directions.

\begin{proposition}\label{mix}
Under \eqref{sym} there is a probability measure $\rho$ on $[0,1]$ such that for $0<x<1$,
\begin{equation}\label{mixture}
 F(x):=\frac{p\hstar^\gamma}{Z}T(\hstar x)
 = x^{-\gamma}\int_0^1\frac{\dd\rho(y)}{1-yx^r}.
\end{equation}
Its moments are
\begin{equation}\label{mom}
 A_j:=\int_0^1 y^j\dd\rho(y)
  =\tau^{2j}\binom{2qj+\kappa-1}{2j}\int U^j\dd\nu,\qquad j=0,1,\ldots .
\end{equation}
\end{proposition}
\begin{proof}
Let $B(t)$ denote the analytic solution near zero of $B=1+tB^q$, $B(0)=1$. In the proof of Lemma~\ref{ann}, $z=h B(t)$ with $t=-\sig h^{q-1}$. At a fixed angle the integrand in \eqref{T} is
\[
 \frac{c}{w}\frac{\partial R^w}{\partial h}
 =\frac{c}{p}a^{-\kappa}h^{-\gamma}
 \frac{B(t)^\kappa}{q-(q-1)B(t)} .
\]
Indeed $R^w=(z/a)^\kappa$ and $\partial z/\partial h=B/(q-(q-1)B)$. By the generating function identity in \cite[eqs.~(9)--(11)]{MP},
\begin{equation}\label{gf}
 \frac{B(t)^\kappa}{q-(q-1)B(t)}
 =\sum_{k\ge0}\binom{qk+\kappa-1}{k}t^k .
\end{equation}
This also follows by applying Lagrange inversion to $B^\kappa$ and differentiating $h^\kappa B(-\sig h^{q-1})^\kappa$ in $h$. Related local angular expansions for a quadratic lower term occur in Chen and Dong~\cite{CD}.

Here $q>1$ and $-1<\kappa-1\le q-1$. The binomial moment theorem of M{\l}otkowski and Penson~\cite[Theorem 3.4]{MP} gives a random variable $V$ supported on $[0,1]$ with
\[
 \E V^k=\tau^k\binom{qk+\kappa-1}{k}.
\]
We have rescaled their random variable by $\tau$. For small $h$ the expansion \eqref{gf} converges uniformly in angle. The odd terms integrate to zero by \eqref{sym}. Since $M\hstar^{q-1}=\tau$, the remaining series for $x^\gamma F(x)$ has coefficients \eqref{mom} in powers of $x^r$. Take $\rho$ to be the law of $V^2U(\theta)$, with $V$ and $\theta$ independent and $\theta$ distributed by $\nu$. Summing the geometric series proves \eqref{mixture} near zero. The two sides are real analytic on $(0,1)$, which proves the formula throughout the interval.
\end{proof}

The representation also gives an inverse statement. Fix the degrees and weights and suppose \eqref{sym} holds. The germ of $T$ at $0^+$ determines $Z$ and the distribution of $\sig$ under $\nu$. In fact $Z=p\lim_{h\downarrow0}h^\gamma T(h)$. By \eqref{gf}, division of the coefficient of $h^{2j(q-1)}$ in $ph^\gamma T/Z$ by $\binom{2qj+\kappa-1}{2j}$ gives $\int\sig^{2j}\dd\nu$. The odd moments vanish and compact support gives determinacy by polynomial approximation. Conversely, these data determine $\hstar$ and the whole period function. No choice of a particular angular parametrization can be recovered from the distribution alone.

\section{Signs of the derivatives}\label{kernel}
Positivity of the coefficients in \eqref{mom} alone does not resolve the signs in the original energy. For example, a power $x^{rj-\gamma}$ with exponent between zero and one contributes negatively to the second derivative. We use the following estimate for each member of the integral in \eqref{mixture}.

\begin{lemma}\label{kernellemma}
Let $1/4\le\gamma<1$, $r>0$ and $r\ge 1-2\gamma$. Every positive even derivative of
\[
 K(x)=\frac{x^{-\gamma}}{1-x^r}
\]
is strictly positive for $0<x<1$.
\end{lemma}
\begin{proof}
Fix an even integer $n\ge2$. When $r\ge1$, the exponents in the series are far enough apart to bound the sum of all negative terms by the first positive term. When $0<r<1$, we separate the real pole and pair the contributions at $s$ and $1/s$ along the cut.

\smallskip\noindent\emph{Case $r\ge1$.}
Termwise differentiation gives
\begin{equation}\label{series}
 \frac{x^{n+\gamma}K^{(n)}(x)}{n!}
  =\sum_{j\ge0}\binom{rj-\gamma}{n}x^{rj}.
\end{equation}
Multiply the series by $n$. Its initial term becomes
\[
 B_n=\gamma\prod_{i=1}^{n-1}(1+\gamma/i).
\]
The negative terms have $\lambda=rj-\gamma$ in an interval $(k,k+1)$ with $k$ even and $0\le k\le n-2$. At most one $\lambda$ occurs per interval. Writing $\lambda=k+t$, $0<t<1$, and bounding the adjacent factors by $t(1-t)\le1/4$ gives
\begin{equation}\label{small}
 \left|\binom{\lambda}{n}\right|
 \le\frac{(k+1)!(n-1-k)!}{4n!}
 =\frac{1}{4\binom{n}{k+1}}.
\end{equation}
For $n=2$ the loss after multiplication by $n$ is at most $1/4$, whereas $B_2\ge5/16$.

For $n\ge4$, the edge intervals $k=0,n-2$ each cost at most $1/6$ after multiplication by $n$. Indeed, at the first edge
\[
 t(1-t)(2-t)(3-t)=t(3-t)[2-t(3-t)]\le1,
\]
and the remaining factors are bounded by $4\cdots(n-1)$. The other edge follows by reflection $\lambda\mapsto n-1-\lambda$. For $n=4$ this suffices since $B_4\ge195/512>1/3$. For even $n\ge6$ the remaining $(n-4)/2$ intervals each cost at most $n/(4\binom n3)$ by \eqref{small}. The total loss is at most
\[
 \frac13+\frac{3(n-4)}{4(n-1)(n-2)}
 \le\frac{49}{120}<\frac{13923}{32768}\le B_6\le B_n .
\]
The first inequality uses $(n-6)(n-7)\ge0$. This proves positivity in \eqref{series}.

\smallskip\noindent\emph{Case $0<r<1$.}
With principal powers in the slit plane, $K(z)$ has just one pole, at $1$. Cauchy's formula along the negative axis gives
\begin{equation}\label{cut}
 K(x)=\frac{1}{r(1-x)}+\int_0^\infty \frac{D(s)}{x+s}\dd s,
 \qquad
 D(s)=\frac{s^{-\gamma}(A-Bs^r)}
                {\pi|1-s^re^{i\pi r}|^2},
\end{equation}
where $A=\sin(\pi\gamma)$ and $B=\sin(\pi(\gamma+r))$. To see this, subtract the pole term and integrate around the cut. The small circle contributes $O(\varepsilon^{1-\gamma})$, the large circle contributes $o(1)$, and the density is $-\operatorname{Im}K(-s+i0)/\pi$. The integral can be differentiated locally under the sign of integration.

If $\gamma+r\ge1$, then $B\le0$ and \eqref{cut} proves the claim. Otherwise $0<B\le A$, since $2\gamma+r\ge1$. In the integral for $K^{(n)}/n!$, pair $s\in(0,1)$ with $1/s$. Apart from the common positive denominator $\pi|1-s^re^{i\pi r}|^2$, their sum is
\[
 \frac{s^{-\gamma}(A-Bs^r)}{(x+s)^{n+1}}
 +\frac{s^{\gamma+r+n-1}(As^r-B)}{(1+xs)^{n+1}}.
\]
The first term is positive. If the second is negative, use
$A-Bs^r\ge B-As^r$, $x+s<1+xs$, and
$s^{-\gamma}>s^{\gamma+r+n-1}$. Thus the paired integral is positive. The pole term has positive even derivatives as well.
\end{proof}

\begin{proof}[Proof of Theorem~\ref{main} under \eqref{sym}]
For $y>0$ the integrand including $x^{-\gamma}$ in \eqref{mixture} equals $y^{\gamma/r}K(xy^{1/r})$. For $y=0$ it is $x^{-\gamma}$. All derivatives at a fixed order are bounded uniformly in $y$ on compact subintervals of $(0,1)$. Lemmas~\ref{parity} and~\ref{kernellemma} give the asserted even signs.

For odd $n$ the derivative $F^{(n)}$ is strictly increasing and is negative near zero by the leading power $x^{-\gamma}$ in \eqref{mixture}. We show that $F(x)\to\infty$ as $x\uparrow1$. At a minimizing ray from Lemma~\ref{ann}, points of the inner ovals approach an equilibrium $z_*\ne0$. Take a closed ball about $z_*$ of radius $\varepsilon<|z_*|$ and a positive Lipschitz constant $D_0$ there for the vector field. Each oval surrounds the origin and must leave the ball. Starting at the point $z_h$ on the minimizing ray, the exit time is at least $D_0^{-1}\log(\varepsilon/|z_h-z_*|)$ by Gronwall's inequality. This proves divergence. If $F^{(n)}\le0$ throughout, Taylor's formula about any interior point would bound $F$ from above to its right by a polynomial of degree at most $n-1$. Hence $F^{(n)}$ has exactly one zero and $F^{(n+1)}>0$ there.
\end{proof}

At the excluded endpoint $p=w$, if $m$ is odd, the same parity argument gives $a>0$ and the axis identities force $u=v$ and $p=2u$. Thus $r=m/u-2$ is a positive integer. Formula \eqref{mixture} holds with $\gamma=0$ by the same proof. The resulting series in $x$ has positive coefficients at all multiples of $r$, so \emph{every} derivative is positive on $(0,1)$.

\section{Location of the zeros}\label{seczeros}
We first calculate the tail of the moment sequence. Let $\theta_i$ be the distinct points of the circle at which $U=1$. In local angular coordinates, write
\[
 1-U(\theta_i+t)=\lambda_i t^{2L_i}+o(t^{2L_i}),
 \qquad \lambda_i>0,\qquad L=\max_i L_i .
\]
Write $\omega=c a^{-\kappa}/Z$ for the density in \eqref{nu} and set
\begin{equation}\label{D}
 \beta=\frac12+\frac{1}{2L},\qquad
 D=\frac{\Gamma(1+1/(2L))}{\sqrt\pi}
       \left(\frac q{q-1}\right)^{\kappa-1/2}
       \sum_{L_i=L}\omega(\theta_i)\lambda_i^{-1/(2L)} .
\end{equation}

\begin{lemma}\label{asymmom}
The measure in \eqref{mixture} satisfies
$\int_0^1y^s\dd\rho(y)\sim D s^{-\beta}$ as $s\to+\infty$ through real values.
\end{lemma}
\begin{proof}
For integer $j$, Stirling's formula gives
\[
 \tau^{2j}\binom{2qj+\kappa-1}{2j}
 =\frac{\tau^{2j}\Gamma(2qj+\kappa)}
 {\Gamma(2j+1)\Gamma(2(q-1)j+\kappa)}
 \sim\frac{1}{2\sqrt{\pi j}}\left(\frac q{q-1}\right)^{\kappa-1/2}.
\]
Outside fixed small disjoint neighborhoods of the $\theta_i$, $U^j$ is exponentially small. Near $\theta_i$ use $t=j^{-1/(2L_i)}s$. After scaling, the integrand is dominated by a constant times $\exp(-\lambda_i s^{2L_i}/2)$ and tends to $\omega(\theta_i)\exp(-\lambda_i s^{2L_i})$. The local integral is therefore asymptotic to
\[
 2\Gamma(1+1/(2L_i))\omega(\theta_i)(j\lambda_i)^{-1/(2L_i)} .
\]
Only $L_i=L$ contribute to the leading term. Equation \eqref{mom} gives \eqref{D}, and monotonicity between consecutive integer moments proves the assertion for real $s$.
\end{proof}

In particular $F(x)\sim D\log(1/(1-x))$ if $L=1$. Indeed compare the coefficients with $D/j$ in the series $\sum A_j x^{rj}$. If $L>1$, the corresponding equivalent is $D\Gamma(1-\beta)[r(1-x)]^{\beta-1}$. This follows by putting $t=-r\log x$ and comparing $t^{1-\beta}\sum_{j\ge1}j^{-\beta}e^{-tj}$ with the integral of $s^{-\beta}e^{-s}$ on the positive half-line.

\begin{lemma}\label{twoterms}
Let $0<\gamma<1$ and $r>0$. Suppose that a probability measure on $[0,1]$ has moments asymptotic to $D s^{-\beta}$ with $D,\beta>0$. Define $F$ by the integral in \eqref{mixture}. On some closed neighborhood of $1/2$, uniformly as the positive integer $n$ tends to infinity,
\begin{align}
 \frac{F^{(n)}(x)}{n!}
 &=(-1)^n\frac{n^{\gamma-1}x^{-n-\gamma}}{\Gamma(\gamma)}(1+o(1))
 \notag\\
 &\quad +D r^{\beta-1} n^{-\beta}(1-x)^{\beta-1-n}(1+o(1)).
 \label{two}
\end{align}
The two relative error terms refer to the individual summands.
\end{lemma}
\begin{proof}
Use the principal branch for powers of a complex variable $z$. For $0\le y\le1$, subtract the singular term at zero and the positive real pole by writing
\[
 G_y(z)=\frac{z^{-\gamma}}{1-yz^r}-z^{-\gamma}
       -\frac{y^{\gamma/r}}{r(1-zy^{1/r})}.
\]
The last term is zero when $y=0$. For $y>0$ the singularity of $G_y$ at $z=y^{-1/r}$ is removable, as is seen by comparing residues. The remaining possible poles have the form $y^{-1/r}e^{2\pi i k/r}$ with $0<|k|<r/2$. There are finitely many such directions. Their points of modulus at least one are all at distance strictly greater than $1/2$ from $1/2$, with a uniform positive gap for fixed $r$. Thus there are $\eta\in(0,1/2)$ and a closed interval $I$ about $1/2$ such that the discs $|z-x|\le x+\eta$, $x\in I$, contain no such pole.

The functions $G_y$ are uniformly bounded on the outer circles, using the two one-sided limits at the cut. For the removable poles this also follows on setting $v=zy^{1/r}$ and subtracting $1/[r(1-v)]$ from $v^{-\gamma}/(1-v^r)$ near $v=1$. On the slit $z=-s$, $0<s<\eta$, the jump is $O(s^{r-\gamma})$ uniformly in $y$, since the first two terms combine to $yz^{r-\gamma}/(1-yz^r)$. The last term has no jump. Cauchy's integral formula, with the circle deformed around this slit, now gives
\begin{align*}
 \frac{|G_y^{(n)}(x)|}{n!}
 &\le C(x+\eta)^{-n}
       +C\int_0^\eta \frac{s^{r-\gamma}}{(x+s)^{n+1}}\dd s\\
 &=O\bigl(x^{-n}n^{\gamma-r-1}\bigr).
\end{align*}
The inner circle at zero disappears since $r-\gamma>-1$. The last bound follows on putting $s=xt$ and extending the resulting beta integral to infinity for large $n$. The term from $z^{-\gamma}$ is exactly
$(-1)^n x^{-n-\gamma}\Gamma(n+\gamma)/(\Gamma(\gamma)\Gamma(n+1))$.
This gives the first term in \eqref{two}, including the integrated error.

It remains to evaluate the contribution of the real poles,
\[
 P_n(x)=\frac1r\int_0^1
     \frac{y^{(n+\gamma)/r}}{(1-xy^{1/r})^{n+1}}\dd\rho(y).
\]
Factor out $(1-x)^{-n-1}/r$. With $t=-\log y$ the remaining integrand for $y>0$ is
\[
 \frac{(1-x)e^{-\gamma t/r}}{1-xe^{-t/r}}\exp(-n\phi_x(t)),\qquad
 \phi_x(t)=\frac{t}{r}+\log\frac{1-xe^{-t/r}}{1-x}.
\]
We have $\phi_x'(t)=1/[r(1-xe^{-t/r})]\ge1/r$. For $0\le t\le n^{-2/3}$ the preceding integrand is
$y^{n/[r(1-x)]}(1+O(n^{-1/3}))$, by Taylor expansion uniformly on $I$. On the complement both the original and the approximating integrands are at most $\exp(-n^{1/3}/r)$, including the value zero at $y=0$. The moment hypothesis therefore gives
\[
 P_n(x)\sim\frac{(1-x)^{-n-1}}{r}\,D\left(\frac{n}{r(1-x)}\right)^{-\beta}
\]
uniformly. This proves the second part of \eqref{two}.
\end{proof}

\begin{proof}[Proof of Theorem~\ref{loc}]
Apply Lemmas~\ref{asymmom} and~\ref{twoterms}. For odd $n$, the ratio of the positive term of \eqref{two} to the magnitude of the negative term is
\[
 D\Gamma(\gamma) r^{\beta-1}x^\gamma(1-x)^{\beta-1}
 n^{1-\beta-\gamma}\left(\frac{x}{1-x}\right)^n(1+o(1)).
\]
At fixed points of $I$ to the left and to the right of $1/2$ this tends respectively to zero and infinity. Theorem~\ref{main} therefore gives $x_n=h_n/\hstar\to1/2$. At the zero the ratio is one. Taking logarithms yields
\[
 n\log\frac{x_n}{1-x_n}=(\beta+\gamma-1)\log n+C_H+o(1),
\]
where
\begin{equation}\label{constant}
 C_H=-\log\bigl(2^{1-\beta-\gamma}\Gamma(\gamma) D r^{\beta-1}\bigr).
\end{equation}
For fixed $\beta,\gamma,r$, put $D_{\mathrm{crit}}=(2^{1-\beta-\gamma}\Gamma(\gamma)r^{\beta-1})^{-1}$. Then $C_H=\log(D_{\mathrm{crit}}/D)$ decreases with $D$ at rate $-1/D$. It is positive, zero or negative according as $D$ is less than, equal to or greater than $D_{\mathrm{crit}}$. Its contribution to $h_n/\hstar$ is $C_H/(4n)$.

The logarithmic identity first gives $x_n-1/2=O((\log n)/n)$. Now use $\log((1/2+t)/(1/2-t))=4t+O(t^3)$ to obtain \eqref{introasym}. For ordinary degrees, $p$ is even and $p\ge4$, so $\gamma\ge1/2$ and $\beta+\gamma-1>0$. The examples below prove the assertion about unequal weights.
\end{proof}

There is an inverse consequence of \eqref{introasym}. For fixed weights and degrees, the odd-order zeros alone determine the outer energy and the largest contact order. Indeed, with both limits taken along odd integers,
\[
 \hstar=2\lim_{n\to\infty} h_n,\qquad
 \frac1{2L}=\lim_{n\to\infty}\frac{4n}{\log n}
 \left(\frac{h_n}{\hstar}-\frac12\right)-\gamma+\frac12 .
\]
After subtraction of the logarithmic term, the limit of the remaining displacement multiplied by $4n$ determines $C_H$ and hence $D$ by \eqref{constant}. No additional nondegeneracy assumption is needed. Analyticity and nonconstancy of $U$ give $L<\infty$, and all summands in \eqref{D} are positive. If several maxima have order $2L$, this procedure recovers their combined contribution.

\begin{example}\label{examples}
Let $(u,v)=(1,2)$, $P=x^4+y^2$ and consider the two choices
\[
 Q_1=x^9,\qquad Q_2=x^9+\frac94x^5y^2+\frac{45}{32}xy^4 .
\]
Both have $p=4$, $m=9$ and $\gamma=1/4$. On $P=1$ write $t=y/x^2$ when $x\ne0$. The absolute values of $Q_i$ there are
\[
 (1+t^2)^{-9/4},\qquad
 \frac{1+(9/4)t^2+(45/32)t^4}{(1+t^2)^{9/4}}.
\]
The second numerator is the quadratic Taylor polynomial of $(1+s)^{9/4}$ at $s=0$ evaluated at $s=t^2$. The third derivative is positive for $s\ge0$. Thus both maxima are one and occur only at $t=0$, with contact orders two and six. At $x=0$ both polynomials vanish. The coordinate $t$ is regular at the two maxima. The outer energy is the same for both centers. With the superscript indicating the system, we get
\[
 \frac{h_n^{(1)}}{\hstar}=\frac12+\frac{\log n}{16n}+O(n^{-1}),\qquad
 \frac{h_n^{(2)}}{\hstar}=\frac12-\frac{\log n}{48n}+O(n^{-1}).
\]
\end{example}

\begin{example}\label{border}
The sign of $C_H$ can decide the side of approach even at fixed contact order. Keep the weights and $P$ of Example~\ref{examples} and take
\[
 Q_\lambda=x^9+\frac94 x^5y^2+
       \left(\frac{45}{32}-\frac{\lambda}{2}\right)xy^4,
 \qquad 0<\lambda\le\frac{45}{16}.
\]
On $P=1$ the numerator in the second quotient of Example~\ref{examples} is reduced by $\lambda t^4/2$ and remains positive for finite $t$. Thus $M=1$ and the only maxima of $Q_\lambda^2$ are $(\pm1,0)$. At both points $1-U=\lambda t^4+O(t^6)$. On the angular circle $t=\sin\theta/\cos^2\theta$ and $|\dd t/\dd\theta|=1$ at the maxima. Hence $L=2$, $\lambda_i=\lambda$, $\omega(\theta_i)=1/Z$ and $\beta+\gamma=1$.

Each half-circle contributes the same integral. Changing variables to $t$ gives
\[
 Z=2\int_{\mathbb R}(1+t^2)^{-3/4}\dd t
  =2\sqrt{\pi}\,\frac{\Gamma(1/4)}{\Gamma(3/4)} .
\]
Substitution into \eqref{D} and \eqref{constant}, using
$\Gamma(1/4)\Gamma(3/4)=\pi\sqrt2$, gives
\[
 D=\frac{\Gamma(3/4)}{4\pi}\left(\frac{9}{5\lambda}\right)^{1/4},
 \qquad C_H=\frac14\log\frac{800\lambda}{9}.
\]
The zeros eventually lie to the left for $\lambda<9/800$ and to the right for $\lambda>9/800$. At equality \eqref{introasym} gives only $h_n/\hstar=1/2+o(1/n)$ and does not decide the side.
\end{example}

\section{A sharp convexity bound without symmetry}\label{even}
Here we drop \eqref{sym}. Positivity of all even derivatives can already fail at the second derivative. We give a degree criterion for this first obstruction and describe equality. Put
\[
 M_0(p,w)=5p-3w+\sqrt{12(2p-w)(p-w)}.
\]

\begin{theorem}\label{convex}
Suppose that $p\ge (3+\sqrt{3})w/4$ and $m>p$. This includes all positive definite lower terms with $p>w$, by Lemma~\ref{parity}.
\begin{enumerate}
\item If $m<M_0(p,w)$, then $T''>0$ on the full period annulus.
\item If $m=M_0(p,w)$, then $T''\ge0$. A zero occurs if and only if $P$ is positive off the origin and there is a unique constant $c_0>0$ such that
\[
 Q(x,y)=c_0P(x,y)^{m/p}\qquad ((x,y)\in\R^2\setminus\{(0,0)\}).
\]
This is a pointwise identity with the positive real power on the right. In this case $T''$, as a function of the energy $h$, has just one zero $h_0$ of order two, where
\[
 s_0=\sqrt{\frac{(2p-w)(p-w)}{(2m-w)(m-w)}},\qquad
 h_0=\left(1+\frac{p}{m}s_0\right)\left(\frac{p s_0}{m c_0}\right)^{p/(m-p)}.
\]
\item If $m>M_0(p,w)$ and $2\operatorname{lcm}(u,v)$ divides both degrees, there is a global center of these degrees for which $T''<0$ on an open interval.
\end{enumerate}
Consequently, for ordinary even degrees $4\le p<m$, convexity for every such center is equivalent to
\begin{equation}\label{threshold}
 m\le 5p-6+\sqrt{24(p-1)(p-2)} .
\end{equation}
\end{theorem}

\begin{proof}
The strict local minimum gives $aR^p+bR^m>0$ for all sufficiently small positive $R$ on each ray. Hence $a\ge0$, and wherever $a=0$ we have $bR^m>0$, so $b>0$. Formula \eqref{T} holds on the inner branch also in this case. Indeed, on $\{b\le0\}$, if nonempty, $a$ has a positive lower bound. On $\{b<0\}$ the radial maxima tend to infinity as $b\to0^-$, so the minimum argument of Lemma~\ref{ann} applies. Elsewhere $H$ increases along each ray, including rays with $a=0$. If $b\ge0$ everywhere, the increasing graphs exhaust the plane. On compact energy intervals inside the annulus both $R$ and $H_R$ along the graphs have positive lower bounds.

Write $f=cR^{w-1}/H_R$ and put $d=m-p$, $\alpha=p-w$, $\delta=m-w$. For $a>0$ define $s=mbR^d/(pa)>-1$. Using $R_h=1/H_R$ and $R s_R=ds$ gives
\begin{align}
 f'&=-\frac{c R^{w-2p}}{p^2a^2(1+s)^3}(\alpha+\delta s),\notag\\
 f''&=\frac{cR^{w-3p}}{p^3a^3(1+s)^5}
              (A+Bs+Cs^2),\label{density}\\
 A&=(2p-w)\alpha,\qquad C=(2m-w)\delta,\qquad B=A+C-3d^2.\notag
\end{align}
For $a=0$, $f=c h^{w/m-1}/(m b^{w/m})$ has positive second derivative. The quadratic in \eqref{density} is related to the calculation in \cite[Section 3.1]{ZL}. With their auxiliary variable written as $V=d/(1+s)$, it satisfies
\[
 \frac{A+Bs+Cs^2}{(1+s)^2}=3V^2+(\alpha-5\delta-w)V+\delta(2\delta+w).
\]
The discriminant in $s$ is
\[
 B^2-4AC=d^2\{m^2-10mp+p^2+6w(m+p)-3w^2\}.
\]
At $m=p$ the polynomial in braces equals $-8p^2+12wp-3w^2\le0$, and its derivative there is $-8p+6w<0$. Its larger root is $M_0(p,w)$. This proves the first assertion and nonnegativity at equality. For $m\ge M_0(p,w)$, $B$ is negative since it cannot vanish there and its leading term as a polynomial in $m$ is $-m^2$.

At equality the quadratic is $C(s-s_0)^2$ with $s_0=\sqrt{A/C}>0$. If $T''(h_0)=0$, its continuous nonnegative integrand must vanish at every angle. Thus $a>0$ and $s=s_0$ on the entire level. The identities $h=aR^p(1+(p/m)s)$ and $s=mbR^d/(pa)$ give
\[
 \frac{b}{a^{m/p}}=\frac{p s_0}{m}
 \left(\frac{1+(p/m)s_0}{h_0}\right)^{(m-p)/p}=:c_0>0.
\]
The right side is independent of direction. Weighted homogeneity gives the identity on the punctured plane, where evaluation at any one point determines $c_0$ uniquely. Conversely, this identity makes $s$ independent of angle and strictly increasing from zero to infinity with $s_h>0$. Solving $s=s_0$ gives the stated energy $h_0$. The factor $(s-s_0)^2$ can be taken outside the integral in \eqref{density}. The remaining integral is strictly positive at $h_0$, proving that the zero has order exactly two.

Finally put $\ell=2\operatorname{lcm}(u,v)$ and, when $\ell$ divides both degrees, take
\[
 G=x^{\ell/u}+y^{\ell/v},\qquad P=G^{p/\ell},\qquad Q=G^{m/\ell}.
\]
This gives a global center with $s$ independent of angle and ranging over $(0,\infty)$. Above the threshold the quadratic has two distinct positive roots, hence $T''$ is negative between the corresponding energies. For ordinary weights $\ell=2$, proving \eqref{threshold}.
\end{proof}

For $p=4$ the bound is $26$. With $G=x^2+y^2$, the Hamiltonian $G^2+G^{13}$ has a double zero of $T''$ at $s=1/10$. For $G^2+G^{14}$ the quadratic in \eqref{density} is $12-312s+1404s^2$, negative at $s=1/10$. Every center with ordinary degrees $p=4$, $m=5$ satisfies both Theorems~\ref{main} and~\ref{loc}.

\backmatter
\section*{Statements and Declarations}
\noindent\textbf{Funding.} No funding was received for this work.

\smallskip\noindent\textbf{Competing interests.} The authors declare no competing interests.

\smallskip\noindent\textbf{Author contributions.} Kuilin Wu and Yongjin Li contributed equally to the research and the preparation of the manuscript.

\smallskip\noindent\textbf{Data availability.} No datasets were generated or analysed in this theoretical study.

\smallskip\noindent\textbf{Use of generative artificial intelligence.} ChatGPT (OpenAI) was used to search the literature, develop and check mathematical arguments, and draft and revise the manuscript. The proofs are analytical and do not rely on numerical experiments.

\end{document}